\documentclass{iaims}
\iaimsmeta{number=2026.0046, version=1, posted={24 November 2026}, report=sh-164, doi=10.5281/zenodo.24498549}

\usepackage{mathtools}
\usepackage{tabularx}
\usepackage{enumitem}
\usepackage[capitalise,nameinlink]{cleveref}

\newtheorem{maintheorem}{Theorem}

\crefname{maintheorem}{Theorem}{Theorems}

\newcommand{\Q}{\mathbb{Q}}
\newcommand{\Z}{\mathbb{Z}}
\newcommand{\R}{\mathbb{R}}
\newcommand{\F}{\mathbb{F}}
\newcommand{\Fb}{\overline{\mathbb{F}}_2}
\newcommand{\Af}{\mathbb{A}_f}
\newcommand{\PP}{\mathbb{P}}
\newcommand{\GL}{\operatorname{GL}}
\newcommand{\SL}{\operatorname{SL}}
\newcommand{\PSL}{\operatorname{PSL}}
\newcommand{\PGL}{\operatorname{PGL}}
\newcommand{\SU}{\operatorname{SU}}
\newcommand{\St}{\mathrm{St}}
\newcommand{\Gal}{\operatorname{Gal}}
\newcommand{\Frob}{\operatorname{Frob}}
\newcommand{\adj}{\operatorname{adj}}

\newcommand{\GQ}{G_{\Q}}
\newcommand{\Gz}{\Gamma_0(q)}
\newcommand{\Gzpm}{\Gamma_0^{\pm}(q)}
\newcommand{\GK}{\Gamma_K}
\newcommand{\Dsym}{\mathcal{D}}
\newcommand{\cH}{\mathcal{H}}
\newcommand{\TT}{\mathbb{T}}
\newcommand{\sltr}{\mathfrak{sl}_3}
\newcommand{\la}{\langle}
\newcommand{\ra}{\rangle}

\begin{document}

\title[Realization of $L_3(8)$ over $\Q$]{Realization of $L_3(8)$  as a Galois group over $\Q$}

\author{T. Shaska}

\address{Institute for Artificial Intelligence and Mathematical Sciences, Auburn Hills, MI, USA}

\email{shaska@i-aims.com}

\date{\today}

\begin{abstract}
We realize the simple group $L_3(8)=\PSL_3(\F_8)$, of order $16\,482\,816$, as a Galois group over $\Q$. More precisely, we show that there are three linearly disjoint Galois extensions of $\Q$ with group $L_3(8)$, unramified outside $\{2,157\}$, $\{2,223\}$ and $\{2,271\}$, respectively; in particular $L_3(8)^3$ is also a Galois group over $\Q$. The extensions are cut out by mod-$2$ Galois representations which, by Scholze's theorem, are attached to Hecke eigenclasses in the Steinberg homology of $\Gamma_0(q)\subset\SL_3(\Z)$; these eigenclasses are found by an exact computation with modular symbols.
\end{abstract}

\maketitle

\section{Introduction}\label{sec:intro}

In \cite{ShaskaU34} the author showed that the unitary group $U_3(4)$ is the Galois group of a regular extension of $\Q(t)$, using a rational point on a reduced Hurwitz curve of genus three. In this paper we turn to the linear group $L_3(8)=\PSL_3(\F_8)$, of order $16\,482\,816$. For $L_3(8)$ the methods based on rigid or nearly rigid generating systems have not, as far as we know, produced a realization; one obstacle is that the only nontrivial rational conjugacy classes of $L_3(8)$ are $2A$, $3A$ and $4A$; see \cite{ATLAS}. To the author's knowledge, the extensions found here are the first realizations of $L_3(8)$ as a Galois group over $\Q$.

Instead of generating systems and Hurwitz curves, we use Galois representations. Since $\gcd(3,8-1)=1$, the group $\SL_3(\F_8)$ has trivial center and
\[
L_3(8)=\PSL_3(\F_8)=\SL_3(\F_8)\cong\PGL_3(\F_8).
\]
A continuous representation $\rho\colon\GQ\to\GL_3(\F_8)$ with image $\SL_3(\F_8)$ therefore gives a Galois extension of $\Q$ with group $L_3(8)$. Scholze \cite{Scholze} attached Galois representations to the Hecke eigensystems in the mod-$p$ cohomology of the locally symmetric spaces for $\GL_n$ over totally real and CM fields. For $\GL_3$ over $\Q$ these spaces include the quotients of the symmetric space by suitable torsion-free congruence subgroups of $\SL_3(\Z)$, such as the group $\Gamma_0(q)\cap\Gamma(4)$ of \cref{sec:bridge}. We search for eigenclasses with eigenvalues in $\F_8$ whose Frobenius polynomials force the image to be all of $\SL_3(\F_8)$, and find them.

Throughout, $\F_8=\F_2(w)$ with $w^3=w+1$, and $V=\F_2^3$ is the natural module of $\GL_3(\F_2)$, on which $\GL_3(\Z)$ acts through reduction modulo $2$. For a prime $q$ let
\[
\Gamma_0(q)=\Bigl\{\gamma\in\SL_3(\Z):\ \gamma_{31}\equiv\gamma_{32}\equiv0\pmod q\Bigr\},
\]
let $\St$ be the Steinberg module of $\Q^3$, and let
\[
W(q,M)=H_0(\Gamma_0(q),\St\otimes_\Z M)
\]
for a finite $\F_2[\GL_3(\F_2)]$-module $M$. This space carries Hecke operators $T(\ell,1)$, $T(\ell,2)$ for primes $\ell\nmid2q$ (\cref{sec:steinberg}).

\begin{maintheorem}\label{thm:main}
For each $q\in\{157,223,271\}$ there is a Galois extension $K_q/\Q$ with
\[
\Gal(K_q/\Q)\cong L_3(8),
\]
unramified at every prime $p\notin\{2,q\}$. The three fields $K_{157}$, $K_{223}$, $K_{271}$ are pairwise distinct and linearly disjoint over $\Q$; in particular their compositum is a Galois extension of $\Q$ with group $L_3(8)^3$, unramified outside $\{2,157,223,271\}$.
\end{maintheorem}

The arithmetic input is the following finite computation, which uses no automorphic theory.

\begin{maintheorem}\label{thm:computation}
The $\F_2$-vector space $W(157,V)$ has dimension $54$. In $W(157,V)\otimes\F_8$ the common eigenspace of $T(3,1)$, $T(3,2)$, $T(5,1)$, $T(5,2)$ with eigenvalues $0$, $w$, $w$, $w^5$ is one-dimensional. On it
\[
T(3,1)=0,\quad T(3,2)=w,\qquad T(7,1)=w^6,\quad T(7,2)=0,
\]
and the eigenvalues of $T(\ell,1)$, $T(\ell,2)$ for all primes $3\le\ell\le97$ are those of \cref{tab:frob}. At levels $223$ and $271$ the dimensions of $W(q,V)$ are $83$ and $97$, respectively; at each level the four eigenvalues given in the caption of \cref{tab:frob} cut out a one-dimensional common eigenspace over $\F_8$, on which $T(\ell,1)$ and $T(\ell,2)$ act by the eigenvalues listed in that table.
\end{maintheorem}

By \cref{thm:attached}, the eigenclass of \cref{thm:computation} has an attached Galois representation $\rho\colon\GQ\to\GL_3(\overline\F_2)$, unramified outside $\{2,157\}$, whose Frobenius at $3$ has characteristic polynomial $x^3+wx+1$ and whose Frobenius at $7$ has characteristic polynomial $x^3+w^6x^2+1=(x+w)(x^2+w^5x+w^6)$. After conjugation $\rho$ takes values in $\SL_3(\F_8)$ (\cref{prop:image}). The first polynomial is irreducible over $\F_8$, so $\rho(\Frob_3)$ has order $73$; the second has the root $w$, of order $7$, so the order of $\rho(\Frob_7)$ is divisible by $7$. The only maximal subgroup of $\SL_3(\F_8)$ of order divisible by $73$ is $73{:}3$, of order $219$, which is prime to $7$. Hence the image is $\SL_3(\F_8)$. The same argument applies at the three levels with the following primes.
\begin{center}
\small
\begin{tabular}{@{}cccc@{}}
\toprule
level $q$ & $f_\ell$ irreducible at & $f_\ell$ has a root $\ne1$ in $\F_8$ at & root\\
\midrule
$157$ & $\ell=3$ & $\ell=7$ & $w$\\
$223$ & $\ell=5$ & $\ell=3$ & $w^4$\\
$271$ & $\ell=3$ & $\ell=7$ & $w^4$\\
\bottomrule
\end{tabular}
\end{center}
The three fields are distinguished by the prime $37$, which is unramified in all of them: its residue degrees in $K_{157}$, $K_{223}$ and $K_{271}$ are $73$, $7$ and $21$ (see the proof of \cref{thm:main} in \cref{sec:computation}).

The proof of \cref{thm:main} has three parts. \Cref{sec:group} contains the group theory: a semisimple $\rho\colon\GQ\to\GL_3(\overline\F_2)$ whose Frobenius polynomials lie in $\F_8[x]$, have constant term $1$, and include an irreducible one and one with a root in $\F_8^\times\smallsetminus\{1\}$, has image conjugate to $\SL_3(\F_8)$. \Cref{sec:steinberg} gives a presentation of $W(q,M)$ by modular symbols, using Bykovskii's presentation of $\St$, and a formula for the Hecke operators using the Ash--Rudolph algorithm; \cref{sec:computation,sec:verification,sec:search} describe the exact computation of $W(q,M)$ and its Hecke operators over $\F_2$, by two independent programs, and the search that found the three levels. \Cref{sec:bridge} connects $W(q,M)$ with Galois representations. The group $\Gamma_0(q)$ contains elements of order two, so Borel--Serre duality at this level does not identify $W(q,M)$ with the degree-three cohomology to which Scholze's theorem applies. We show that $W(q,M)$ is a Hecke-equivariant quotient of $H_0(\Gamma_K,\St\otimes M)$ for the torsion-free group $\Gamma_K=\Gamma_0(q)\cap\Gamma(4)$, that the weight $M$ becomes trivial at this level, and that $H_0(\Gamma_K,\St\otimes\F_2)\cong H^3(\Gamma_K,\F_2)$ is the cohomology of a locally symmetric space $X_K$ for $\GL_3/\Q$. Scholze's theorem then attaches a Galois representation to every eigensystem in $W(q,M)$.

For a totally real base field, Scholze's theorem \cite[Theorem~1.0.3]{Scholze} assumes Arthur's endoscopic classification of the automorphic representations of quasi-split symplectic groups \cite{Arthur}. Arthur's work relies on the stabilization of the twisted trace formula, proved by M\oe glin and Waldspurger \cite{MW} under the twisted weighted fundamental lemma, and on several results announced in \cite{Arthur}. The announced results were established by Atobe, Gan, Ichino, Kaletha, M\'inguez and Shin, who isolate the twisted weighted fundamental lemma as the remaining input \cite[\S0.4]{AGIKMS}. Halleck-Dub\'e proves the weighted fundamental lemma for Lie algebras of unramified quasi-split groups and its nonstandard variant \cite[Theorems~16.6 and~17.9]{HalleckDube}. By Waldspurger's reduction these give the twisted weighted fundamental lemma in all sufficiently large residue characteristics, which suffices for the stabilization since the finitely many excluded places can be put into the exceptional set of the trace formula; Halleck-Dub\'e concludes that the endoscopic classification for quasi-split classical groups is unconditional \cite[\S1.14]{HalleckDube}. Thus Scholze's theorem holds for $\GL_3$ over $\Q$. The papers \cite{AGIKMS} (version~3) and \cite{HalleckDube} (version~1) are recent preprints; \cref{thm:main} depends on them only through Scholze's theorem.

The arithmetic input, \cref{thm:computation}, is exact linear algebra over $\F_2$ and $\F_8$; the passage to Galois representations uses Scholze's theorem and the Borel--Serre duality of \cref{lem:duality}, which respects the Hecke operators up to exchanging $T_{1,\ell}$ and $T_{2,\ell}$. \Cref{thm:main} gives number fields. A regular realization of $L_3(8)$ over $\Q(t)$ remains open, and so does an explicit defining polynomial for a subfield of degree $73$ of $K_{157}$, whose Galois group could then be certified directly (\cref{sec:remarks}).

We write $\GQ=\Gal(\overline\Q/\Q)$, and for a finite set $S$ of primes, $G_{\Q,S}$ for the Galois group of the maximal extension of $\Q$ unramified at all primes outside $S$. At an unramified prime $\ell$, $\Frob_\ell$ denotes geometric Frobenius. Row vectors are written $x=(x_1,x_2,x_3)$, and $e_3=(0,0,1)$. Matrices act on column vectors from the left and on row vectors from the right. For a square matrix $A$, $\adj A$ is its adjugate, so $A\adj A=\det(A)I$. For a prime $q$, $P_q\subset\GL_3(\F_q)$ is the group of matrices whose third row is $(0,0,*)$, the stabilizer of the point $[e_3]$ of $\PP^2(\F_q)$ under the right action. For a polynomial $f(x)=x^3+a_1x^2+a_2x+1$ we write $f^*(x)=x^3f(1/x)=x^3+a_2x^2+a_1x+1$.

\section{Group theory}\label{sec:group}

The group $\SL_3(\F_8)$ has order
\[
8^3(8^2-1)(8^3-1)=2^9\cdot3^2\cdot7^2\cdot73=16\,482\,816
\]
and trivial center, and it is simple. Its maximal subgroups are, up to conjugacy \cite{ATLAS},
\[
2^6{:}(7\times L_2(8))\ \text{(two classes)},\qquad 7^2{:}S_3,\qquad 73{:}3,\qquad L_3(2),
\]
of orders $225\,792$, $294$, $219$ and $168$.

\begin{lemma}\label[lemma]{lem:orders}
Let $g\in\SL_3(\F_8)$ have characteristic polynomial $f$.
\begin{enumerate}[label=(\alph*)]
\item If $f$ is irreducible over $\F_8$, then $g$ has order $73$.
\item If $f$ has a root $a\in\F_8$ with $a\ne1$, then the order of $g$ is divisible by $7$.
\end{enumerate}
\end{lemma}

\begin{proof}
(a) The roots of $f$ are $\alpha,\alpha^8,\alpha^{64}\in\F_{512}$, pairwise distinct, so $g$ is semisimple with these eigenvalues. Their product is $\det g=1$, so $\alpha^{73}=\alpha^{1+8+64}=1$. Since $\alpha\notin\F_8$ we have $\alpha\ne1$, and since $73$ is prime, $\alpha$ and $g$ have order $73$.

(b) The group $\F_8^\times$ is cyclic of order $7$, so $a$ has order $7$. If $g^n=1$, then every eigenvalue of $g$, in particular $a$, satisfies $a^n=1$, so $7$ divides $n$.
\end{proof}

\begin{lemma}\label[lemma]{lem:generation}
A subgroup of $\SL_3(\F_8)$ which contains an element of order $73$ and an element of order divisible by $7$ is the whole group.
\end{lemma}

\begin{proof}
A proper subgroup lies in a maximal subgroup. Among the maximal subgroups only $73{:}3$ has order divisible by $73$, and $7$ does not divide $219$.
\end{proof}

\begin{lemma}\label[lemma]{lem:disjoint}
Let $G$ be a finite nonabelian simple group and let $K_1,\dots,K_r$ be pairwise distinct Galois extensions of $\Q$ with $\Gal(K_i/\Q)\cong G$. Then $K_1,\dots,K_r$ are linearly disjoint over $\Q$, that is, restriction gives an isomorphism $\Gal(K_1\cdots K_r/\Q)\cong\prod_{i=1}^r\Gal(K_i/\Q)\cong G^r$.
\end{lemma}

\begin{proof}
We use induction on $r$, the case $r=1$ being trivial. Let $L=K_1\cdots K_{r-1}$, so that restriction identifies $\Gal(L/\Q)$ with $G_1\times\dots\times G_{r-1}$, $G_i=\Gal(K_i/\Q)$. The field $K_r\cap L$ is Galois over $\Q$, and its group is a quotient of $G_r$; since $G_r$ is simple, $K_r\cap L$ is $\Q$ or $K_r$. Suppose $K_r\subseteq L$, and let $\phi\colon G_1\times\dots\times G_{r-1}\to\Gal(K_r/\Q)$ be the restriction, a surjection onto a group isomorphic to $G$. The images $\phi(G_i)$ are normal subgroups of $\Gal(K_r/\Q)$ which commute with each other and generate it. Each is trivial or everything, and two of them cannot both be everything, since $G$ is nonabelian. Hence there is exactly one $i$ with $\phi(G_i)\ne1$, and $\ker\phi=\prod_{j\ne i}G_j$ because both sides have index $|G|$. The fixed field of $\prod_{j\ne i}G_j$ in $L$ is $K_i$, so $K_r=K_i$, a contradiction. Therefore $K_r\cap L=\Q$, and since $K_r$ and $L$ are Galois over $\Q$, restriction gives $\Gal(LK_r/\Q)\cong\Gal(L/\Q)\times G_r$.
\end{proof}

\begin{lemma}\label[lemma]{lem:descent}
Let $k$ be a finite field, $\Gamma$ a finite group, and $\rho\colon\Gamma\to\GL_n(\bar k)$ a semisimple representation such that the characteristic polynomial of $\rho(\gamma)$ lies in $k[x]$ for every $\gamma\in\Gamma$. Then $\rho$ is conjugate in $\GL_n(\bar k)$ to a representation with values in $\GL_n(k)$.
\end{lemma}

\begin{proof}
Let $F$ be the Frobenius endomorphism of $\GL_n(\bar k)$ relative to $k$, raising entries to the power $|k|$. The representation $F\circ\rho$ is semisimple with the same characteristic polynomials as $\rho$, so by the Brauer--Nesbitt theorem \cite[Theorem~30.16]{CR} there is $A\in\GL_n(\bar k)$ with $F(\rho(\gamma))=A\rho(\gamma)A^{-1}$ for all $\gamma$. By Lang's theorem \cite{Lang} the map $B\mapsto B^{-1}F(B)$ of $\GL_n(\bar k)$ is surjective; choose $B$ with $F(B)=BA^{-1}$. Then
\[
F\bigl(B\rho(\gamma)B^{-1}\bigr)=F(B)A\rho(\gamma)A^{-1}F(B)^{-1}=B\rho(\gamma)B^{-1},
\]
so $B\rho B^{-1}$ takes values in $\GL_n(\bar k)^F=\GL_n(k)$.
\end{proof}

\begin{proposition}\label[proposition]{prop:image}
Let $S$ be a finite set of primes and $\rho\colon G_{\Q,S}\to\GL_3(\Fb)$ a continuous semisimple representation. Suppose that for every prime $\ell\notin S$ the characteristic polynomial of $\rho(\Frob_\ell)$ has the form $f_\ell=x^3+a_1(\ell)x^2+a_2(\ell)x+1$ with $a_1(\ell),a_2(\ell)\in\F_8$, and that for some $\ell_1,\ell_2\notin S$
\begin{enumerate}[label=(\roman*)]
\item $f_{\ell_1}$ is irreducible over $\F_8$, and
\item $f_{\ell_2}$ has a root $a\in\F_8$ with $a\ne1$.
\end{enumerate}
Then $\rho$ is conjugate to a surjection $G_{\Q,S}\to\SL_3(\F_8)$. In particular the fixed field of $\ker\rho$ is a Galois extension of $\Q$ with group $L_3(8)$, unramified at all primes outside $S$.
\end{proposition}

\begin{proof}
The group $G_{\Q,S}$ is compact and $\GL_3(\Fb)$ is discrete, so $\rho$ has finite image and factors through $\Gamma=\Gal(L/\Q)$ for a finite Galois extension $L/\Q$ unramified outside $S$. By Chebotarev's density theorem every conjugacy class of $\Gamma$ contains the Frobenius element of a prime of $L$ above some $\ell\notin S$. Characteristic polynomials are constant on conjugacy classes, so every element of $\rho(\Gamma)$ has characteristic polynomial in $\F_8[x]$ with constant term $1$, that is, with determinant $1$. By \cref{lem:descent}, after conjugation $\rho$ takes values in $\GL_3(\F_8)$, hence in $\SL_3(\F_8)$. By \cref{lem:orders} the image contains $\rho(\Frob_{\ell_1})$, of order $73$, and $\rho(\Frob_{\ell_2})$, of order divisible by $7$, so it is $\SL_3(\F_8)$ by \cref{lem:generation}.
\end{proof}

\section{Steinberg homology and modular symbols}\label{sec:steinberg}

Let $\mathcal T$ be the Tits building of $\Q^3$: the graph whose vertices are the lines and planes of $\Q^3$ and whose edges are the incidences. The Steinberg module is $\St=H_1(\mathcal T;\Z)$, with the natural action of $\GL_3(\Q)$. For nonzero $v_1,v_2,v_3\in\Q^3$ the \emph{modular symbol} $[v_1,v_2,v_3]\in\St$ is zero if the $v_i$ are linearly dependent, and otherwise the class of the hexagon
\[
\la v_1\ra-\la v_1,v_2\ra-\la v_2\ra-\la v_2,v_3\ra-\la v_3\ra-\la v_3,v_1\ra-\la v_1\ra .
\]
For a $3\times3$ matrix $A$ with columns $v_1,v_2,v_3$ we write $[A]=[v_1,v_2,v_3]$. The following properties are standard \cite{AR}:
\begin{enumerate}[label=(MS\arabic*)]
\item\label{ms:scal} $[cv_1,v_2,v_3]=[v_1,v_2,v_3]$ for $c\in\Q^\times$;
\item\label{ms:perm} $[v_{\tau1},v_{\tau2},v_{\tau3}]=\operatorname{sgn}(\tau)[v_1,v_2,v_3]$ for $\tau\in S_3$;
\item\label{ms:cocycle} $[v_1,v_2,v_3]=[u,v_2,v_3]+[v_1,u,v_3]+[v_1,v_2,u]$ for every nonzero $u\in\Q^3$;
\item\label{ms:equiv} $g[v_1,v_2,v_3]=[gv_1,gv_2,gv_3]$ for $g\in\GL_3(\Q)$, that is, $g[A]=[gA]$;
\item\label{ms:unimod} $\St$ is generated by the \emph{unimodular} symbols $[U]$, $U\in\GL_3(\Z)$.
\end{enumerate}
By \ref{ms:scal}, scalar matrices act trivially on $\St$. Property \ref{ms:unimod} follows from the next lemma.

\begin{lemma}[Ash--Rudolph \cite{AR}]\label[lemma]{lem:AR}
Let $A\in M_3(\Z)$ with $D=\det A$ and $|D|>1$. There is $s\in\Z^3$ with $\adj(A)s\not\equiv0\pmod D$. For such $s$, let $t\in\Z^3$ be the vector with $t\equiv\adj(A)s\pmod D$ and entries in $(-|D|/2,|D|/2]$, and put $u=At/D$. Then $u\in\Z^3\smallsetminus\{0\}$, and if $A_j$ denotes $A$ with its $j$-th column replaced by $u$, then $\det A_j=t_j$ and
\[
[A]=\sum_{j\,:\,t_j\ne0}[A_j].
\]
Iterating, $[A]$ is a sum of unimodular symbols.
\end{lemma}

\begin{proof}
If $\adj(A)\equiv0\pmod D$ then $\adj(A)/D$ is an integral inverse of $A$, contradicting $|D|>1$. Next $At\equiv A\adj(A)s=Ds\equiv0\pmod D$, so $u$ is integral, and $u\ne0$ because $t\ne0$. By Cramer's rule $\det A_j=D\,(A^{-1}u)_j=t_j$, so $A_j$ is singular exactly when $t_j=0$. The identity is \ref{ms:cocycle} with this $u$, the singular terms being zero. Since $|t_j|<|D|$ the procedure terminates.
\end{proof}

\begin{theorem}[Bykovskii \cite{Bykovskii}]\label{thm:bykovskii}
As an abelian group, $\St$ is generated by the symbols $[U]$, $U\in\GL_3(\Z)$, subject only to the relations
\begin{enumerate}[label=(B\arabic*)]
\item $[U]=[U\operatorname{diag}(-1,1,1)]$;
\item $[U\pi]=\operatorname{sgn}(\pi)[U]$ for every permutation matrix $\pi$;
\item $[U]=[U(I+E_{12})]+[U(I+E_{21})]$, that is, $[v_1,v_2,v_3]=[v_1,v_1+v_2,v_3]+[v_1+v_2,v_2,v_3]$.
\end{enumerate}
\end{theorem}

Let $q\ge5$ be prime. Besides $\Gz$ we use
\[
\Gzpm=\{\gamma\in\GL_3(\Z):\gamma\bmod q\in P_q\}=\Gz\times\{\pm I\}.
\]
A \emph{coefficient module} is a finite-dimensional $\F_2$-vector space $M$ with a linear action of $\GL_3(\F_2)$; every integral matrix of odd determinant acts on $M$ through its reduction modulo $2$. Examples are $\F_2$, $V=\F_2^3$ (column vectors), its dual $V^*$, and the module $\sltr$ of trace-zero matrices under conjugation, which is the Steinberg module of $\GL_3(\F_2)$. The group $\GL_3(\Z)$ acts diagonally on $\St\otimes M$, and we put
\[
W(q,M)=H_0(\Gz,\St\otimes M)=H_0(\Gzpm,\St\otimes M),
\]
the two groups of coinvariants being equal because $-I$ acts trivially on $\St$ and on $M$.

Let $\PP=\PP^2(\F_q)$, the set of nonzero row vectors modulo scalars, with the right action of $\GL_3(\Z)$ through reduction modulo $q$. The map $\gamma\mapsto[e_3\gamma]$ induces a bijection $\Gzpm\backslash\GL_3(\Z)\to\PP$: it is surjective because $\SL_3(\Z)\to\SL_3(\F_q)$ is surjective, and $[e_3\gamma]=[e_3\gamma']$ exactly when $\gamma'\gamma^{-1}\in\Gzpm$.

\begin{proposition}\label[proposition]{prop:presentation}
For $x\in\PP$ and $n\in M$ put
\[
\la x,n\ra=[Q]\otimes Qn\ \in W(q,M),
\]
where $Q\in\GL_3(\Z)$ is any matrix whose bottom row represents $x$. This is well defined and linear in $n$, and $W(q,M)$ is the $\F_2$-vector space generated by the symbols $\la x,n\ra$ subject only to the relations
\begin{enumerate}[label=(R\arabic*)]
\item\label{r:mono} $\la x,n\ra=\la x\sigma,\sigma^{-1}n\ra$ for every signed permutation matrix $\sigma$;
\item\label{r:manin} $\la x,n\ra=\la xE,E^{-1}n\ra+\la xE',E'^{-1}n\ra$, where $E=I+E_{21}$ and $E'=I+E_{12}$.
\end{enumerate}
\end{proposition}

Concretely, $(a,b,c)E=(a+b,b,c)$ and $(a,b,c)E'=(a,a+b,c)$.

\begin{proof}
If $Q,Q'$ have bottom rows representing $x$, then $Q'=\gamma Q$ with $\gamma\in\Gzpm$, and $[Q']\otimes Q'n=\gamma\bigl([Q]\otimes Qn\bigr)$ has the same image in the coinvariants as $[Q]\otimes Qn$. For $U\in\GL_3(\Z)$ and $m\in M$ we have $[U]\otimes m=\la[e_3U],U^{-1}m\ra$.

By \cref{thm:bykovskii} and right exactness of $-\otimes M$, $\St\otimes M$ is the quotient of $F=\bigoplus_{U\in\GL_3(\Z)}[U]\otimes M$ by the span of the elements $r\otimes m$, where $r$ runs over the relations (B1)--(B3) and $m$ over $M$. This span is $\GL_3(\Z)$-stable, since $\GL_3(\Z)$ acts by left multiplication on $U$ and the relations multiply $U$ on the right. Taking coinvariants is right exact, so $W(q,M)$ is the quotient of $F_{\Gzpm}$ by the image of the relations. Since $\GL_3(\Z)$ permutes the summands of $F$ simply transitively, the map $[U]\otimes m\mapsto\bigl([e_3U],U^{-1}m\bigr)$ identifies $F_{\Gzpm}$ with $\bigoplus_{x\in\PP}M$. Under this identification the relation $[U]\otimes m=[U\sigma]\otimes m$ becomes \ref{r:mono} with $n=U^{-1}m$, signs being irrelevant modulo $2$; the matrices of (B1) and (B2) generate the group of signed permutation matrices. The relation (B3) becomes \ref{r:manin}.
\end{proof}

Let $\ell\nmid2q$ be prime and $k\in\{1,2,3\}$. Let $\Delta^{(k)}_\ell$ be the set of $g\in M_3(\Z)$ such that $\Z^3/\Z^3g\cong(\Z/\ell)^k$, where $\Z^3g$ is the lattice spanned by the rows of $g$. It is stable under left and right multiplication by $\GL_3(\Z)$, and $g\mapsto\Z^3g$ identifies $\GL_3(\Z)\backslash\Delta^{(k)}_\ell$ with the set of sublattices $L\subset\Z^3$ with $\Z^3/L\cong(\Z/\ell)^k$. A set of representatives is given by the Hermite normal forms
\begin{align*}
\cH^{(1)}_\ell&=\Bigl\{\begin{psmallmatrix}\ell&0&0\\0&1&0\\0&0&1\end{psmallmatrix},\ \begin{psmallmatrix}1&a&0\\0&\ell&0\\0&0&1\end{psmallmatrix},\ \begin{psmallmatrix}1&0&a\\0&1&b\\0&0&\ell\end{psmallmatrix}\Bigr\},\\
\cH^{(2)}_\ell&=\Bigl\{\begin{psmallmatrix}\ell&0&0\\0&\ell&0\\0&0&1\end{psmallmatrix},\ \begin{psmallmatrix}\ell&0&0\\0&1&a\\0&0&\ell\end{psmallmatrix},\ \begin{psmallmatrix}1&a&b\\0&\ell&0\\0&0&\ell\end{psmallmatrix}\Bigr\},\qquad\cH^{(3)}_\ell=\{\ell I\},
\end{align*}
with $0\le a,b<\ell$; there are $\ell^2+\ell+1$ matrices in $\cH^{(1)}_\ell$ and in $\cH^{(2)}_\ell$. Put
\[
\Delta^{(k)}_0=\{g\in\Delta^{(k)}_\ell:\ g\bmod q\in P_q\},
\]
which is stable under left and right multiplication by $\Gzpm$. Every $g\in\Delta^{(k)}_\ell$ acts on $\St\otimes M$, on $\St$ through $\GL_3(\Q)$ and on $M$ through $g\bmod2$.

\begin{definition}\label[definition]{def:hecke}
For $a\in W(q,M)$ choose $\tilde a\in\St\otimes M$ with class $a$, and let $T(\ell,k)\,a$ be the class of $\sum_{g}g\,\tilde a$, where $g$ runs over a set of representatives of $\Gzpm\backslash\Delta^{(k)}_0$.
\end{definition}

\begin{lemma}\label[lemma]{lem:hecke}
\begin{enumerate}[label=(\alph*)]
\item $T(\ell,k)$ is a well-defined endomorphism of $W(q,M)$.
\item The map $\Gzpm\backslash\Delta^{(k)}_0\to\GL_3(\Z)\backslash\Delta^{(k)}_\ell$ is bijective.
\item For $x\in\PP$, $n\in M$ and $Q\in\GL_3(\Z)$ with bottom row representing $x$,
\[
T(\ell,k)\la x,n\ra=\sum_{H\in\cH^{(k)}_\ell}\ \sum_{U}\ \bigl\la\,[e_3\adj(H)\,U],\ U^{-1}HQ\,n\,\bigr\ra,
\]
where for each $H$ the inner sum is over the unimodular matrices $U$ in any expression $[HQ]=\sum_U[U]$ in $\St\otimes\F_2$, for instance the one given by \cref{lem:AR}.
\item $T(\ell,3)$ is the identity.
\end{enumerate}
\end{lemma}

\begin{proof}
(a) The set $\Gzpm\backslash\Delta^{(k)}_0$ is finite by (b). Replacing a representative $g$ by $\gamma g$ with $\gamma\in\Gzpm$ changes $g\tilde a$ by $\gamma(g\tilde a)-g\tilde a$, which is zero in the coinvariants. Replacing $\tilde a$ by $\tilde a+\gamma b-b$ with $\gamma\in\Gzpm$ and $b\in\St\otimes M$ changes the sum by $\sum_g g\gamma b-\sum_g gb$; since right multiplication by $\gamma$ permutes $\Gzpm\backslash\Delta^{(k)}_0$, the elements $g\gamma$ are again a set of representatives, so this difference is zero in the coinvariants by the first remark.

(b) If $g,g'\in\Delta^{(k)}_0$ and $g'=\gamma g$ with $\gamma\in\GL_3(\Z)$, then $\gamma=g'g^{-1}$ reduces modulo $q$ into $P_q$, so $\gamma\in\Gzpm$; this is injectivity. Given $H\in\Delta^{(k)}_\ell$, choose $\gamma\in\GL_3(\Z)$ whose bottom row is congruent modulo $q$ to a multiple of $e_3\adj(H)$; this is possible since $\SL_3(\Z)\to\SL_3(\F_q)$ is surjective. Then $e_3\gamma H\equiv c\,e_3\adj(H)H=c\det(H)e_3$, so $\gamma H\in\Delta^{(k)}_0$; this is surjectivity.

(c) For $H\in\cH^{(k)}_\ell$ choose $\gamma_H$ as in (b), so that $\{\gamma_HH\}$ represents $\Gzpm\backslash\Delta^{(k)}_0$ and $e_3\gamma_H\equiv c_H\,e_3\adj(H)\pmod q$. Then
\begin{align*}
T(\ell,k)\la x,n\ra&=\sum_H[\gamma_HHQ]\otimes\gamma_HHQn=\sum_H\sum_U[\gamma_HU]\otimes\gamma_HHQn\\
&=\sum_H\sum_U\la[e_3\gamma_HU],\,U^{-1}HQn\ra,
\end{align*}
and $[e_3\gamma_HU]=[e_3\adj(H)U]$.

(d) $\Delta^{(3)}_0=\Gzpm\cdot\ell I$, and $\ell I$ acts trivially on $\St$ and on $M$.
\end{proof}

The operators $T(\ell,1)$ and $T(\ell,2)$ are the usual Hecke operators of the double cosets of $\operatorname{diag}(1,1,\ell)$ and $\operatorname{diag}(1,\ell,\ell)$ with respect to $\Gzpm$. For primes $\ell\nmid2q$ they commute with each other; this is deduced in the proof of \cref{thm:attached} from the commutativity of the spherical Hecke algebras of $\GL_3(\Q_\ell)$, and we have also checked it numerically in every case used below.

\begin{remark}\label[remark]{rem:torsion}
For a prime $p\ge5$ and coefficients of characteristic $p$, $H_0(\Gz,\St\otimes M)\cong H^3(\Gz,M)$, because the torsion of $\Gz$ has order prime to $p$. For $p=2$ this fails: $\Gz$ contains $\operatorname{diag}(-1,-1,1)$, and $W(q,M)$ need not be a cohomology group of $\Gz$. The next section explains why this does not matter for our purposes.
\end{remark}

\section{From Steinberg homology to Galois representations}\label{sec:bridge}

Fix a prime $q\ge5$ and a coefficient module $M$.

Let $K=\prod_pK_p\subset\GL_3(\Af)$ with
\begin{gather*}
K_2=\ker\bigl(\GL_3(\Z_2)\to\GL_3(\Z/4)\bigr),\qquad K_q=\{k\in\GL_3(\Z_q):k\bmod q\in P_q\},\\
K_p=\GL_3(\Z_p)\quad(p\ne2,q).
\end{gather*}
Let $\Dsym=\GL_3(\R)/\R_{>0}O(3)$, which is connected and diffeomorphic to $\SL_3(\R)/\mathrm{SO}(3)$, and
\[
X_K=\GL_3(\Q)\backslash\bigl(\Dsym\times\GL_3(\Af)/K\bigr),
\]
the locally symmetric space of \cite{Scholze}.

\begin{lemma}\label[lemma]{lem:XK}
Let $\GK=\GL_3(\Q)\cap K$. Then
\[
\GK=\Gz\cap\Gamma(4)=\{\gamma\in\SL_3(\Z):\gamma\equiv I\pmod4,\ \gamma\bmod q\in P_q\},
\]
$\GK$ is torsion-free, and $X_K=\GK\backslash\Dsym$. In particular $H^i(X_K,\F_2)=H^i(\GK,\F_2)$.
\end{lemma}

\begin{proof}
An element of $\GL_3(\Q)\cap K$ lies in $\GL_3(\Z)$, so its determinant is $\pm1$, and it is $\equiv1\pmod4$ because of $K_2$; hence it is $1$. This gives the description of $\GK$, which is torsion-free because it is contained in $\Gamma(4)$ (Minkowski). Next, $\det K=(1+4\Z_2)\times\prod_{p\ne2}\Z_p^\times$ and $\widehat\Z^\times=\{\pm1\}\cdot\det K$, so $\Q^\times\det K=\Af^\times$. By strong approximation for $\SL_3$, $\GL_3(\Q)\backslash\GL_3(\Af)/K$ is in bijection with $\Q^\times\backslash\Af^\times/\det K$, which is a single point. As $\Dsym$ is connected, $X_K=\GK\backslash\Dsym$, and since $\Dsym$ is contractible and $\GK$ acts freely, $H^i(X_K,\F_2)=H^i(\GK,\F_2)$.
\end{proof}

For $\ell\nmid2q$ and $k\in\{1,2,3\}$ let $t^{(k)}_\ell\in\GL_3(\Af)$ be the element equal to $\operatorname{diag}(\ell,\dots,\ell,\allowbreak1,\dots,1)$, with $k$ entries $\ell$, at the place $\ell$ and to $I$ elsewhere. Write $T_{k,\ell}$ for the double-coset operator on $H^*(X_K,-)$ defined by the characteristic function of $Kt^{(k)}_\ell K$. Put
\[
\Delta^{(k)}_K=\GL_3(\Q)\cap Kt^{(k)}_\ell K=\{g\in\Delta^{(k)}_\ell:\ g\equiv I\pmod 4,\ g\bmod q\in P_q\}.
\]
The second description holds because $g\in K_p$ for $p\ne\ell$ and $g\in\GL_3(\Z_\ell)t^{(k)}_\ell\GL_3(\Z_\ell)$ force $g$ to be integral with $\Z^3/\Z^3g\cong(\Z/\ell)^k$. Elements of $\Delta^{(k)}_K$ have determinant $\pm\ell^k\equiv1\pmod 4$. The set $\Delta^{(k)}_K$ is a single double coset $\GK g\GK$: by \cref{lem:compare} below, $\GK\backslash\Delta^{(k)}_K$ is in bijection with the set of lattices $L$ with $\Z^3/L\cong(\Z/\ell)^k$, and $\GK$, whose image in $\GL_3(\F_\ell)$ is $\SL_3(\F_\ell)$ by strong approximation, permutes these lattices transitively. Under the identification of \cref{lem:XK}, $T_{k,\ell}$ acts on $H^*(\GK,\F_2)$ as the classical Hecke operator of the $\GK$-bistable set $\Delta^{(k)}_K$ \cite[\S3.1]{Shimura}. In homology, for $a\in H_0(\GK,\St\otimes M)$ with a lift $\tilde a\in\St\otimes M$, we let $T^K_{k,\ell}a$ be the class of $\sum_g g\tilde a$, where $g$ runs over a set of representatives of $\GK\backslash\Delta^{(k)}_K$; this is well defined by the argument of \cref{lem:hecke}(a), using \cref{lem:compare} below for the finiteness of $\GK\backslash\Delta^{(k)}_K$.

\begin{lemma}\label[lemma]{lem:Tthree}
$T_{3,\ell}$ acts as the identity on $H^*(X_K,\F_2)$, and $T^K_{3,\ell}$ acts as the identity on $H_0(\GK,\St\otimes M)$.
\end{lemma}

\begin{proof}
Let $\varepsilon=\pm1$ with $\varepsilon\ell\equiv1\pmod4$. Then $\Delta^{(3)}_K=\GK\cdot\varepsilon\ell I$. The scalar $\varepsilon\ell I$ acts trivially on $\Dsym$, on $\St$, and on $\F_2$ and $M$.
\end{proof}

\begin{lemma}\label[lemma]{lem:compare}
The natural surjection $\pi\colon H_0(\GK,\St\otimes M)\to H_0(\Gzpm,\St\otimes M)=W(q,M)$ satisfies $\pi\circ T^K_{k,\ell}=T(\ell,k)\circ\pi$ for all $\ell\nmid2q$ and $k\in\{1,2,3\}$.
\end{lemma}

\begin{proof}
We have $\GK\subset\Gzpm$ and $\Delta^{(k)}_K\subset\Delta^{(k)}_0$, so it suffices to show that the map $\GK\backslash\Delta^{(k)}_K\to\Gzpm\backslash\Delta^{(k)}_0$ is bijective: then a set of representatives $\{g\}$ of $\GK\backslash\Delta^{(k)}_K$ is also one of $\Gzpm\backslash\Delta^{(k)}_0$, and for a lift $\tilde a$ of $a$, which is also a lift of $\pi(a)$, both $\pi(T^K_{k,\ell}a)$ and $T(\ell,k)\pi(a)$ are the class of $\sum_g g\tilde a$ in $W(q,M)$. By \cref{lem:hecke}(b) both sets map to the set of lattices $L\subset\Z^3$ with $\Z^3/L\cong(\Z/\ell)^k$ via $g\mapsto\Z^3g$, the second one bijectively. It remains to see that $\GK\backslash\Delta^{(k)}_K\to\{L\}$ is bijective.

Injectivity: if $\Z^3g=\Z^3g'$ with $g,g'\in\Delta^{(k)}_K$, then $\gamma=g'g^{-1}\in\GL_3(\Z)$, $\gamma\equiv I\pmod4$ and $\gamma\bmod q\in P_q$, so $\gamma\in\GK$ by \cref{lem:XK}.

Surjectivity: given $L$, choose $g_0\in\Delta^{(k)}_0$ with $\Z^3g_0=L$. Its reduction modulo $4$ lies in $\GL_3(\Z/4)$ and has determinant $\pm1$. By the Chinese remainder theorem and the surjectivity of $\SL_3(\Z)\to\SL_3(\Z/4q)$, applied after multiplying by $\operatorname{diag}(-1,1,1)$ if necessary to fix the determinant, there is $\gamma\in\GL_3(\Z)$ with $\gamma\equiv g_0^{-1}\pmod4$ and $\gamma\bmod q\in P_q$. Then $g=\gamma g_0\in\Delta^{(k)}_K$ and $\Z^3g=L$.
\end{proof}

\begin{lemma}\label[lemma]{lem:weight}
Every element of $\GK$ and of the double coset $\Delta^{(k)}_K$ acts trivially on $M$. Hence $H_0(\GK,\St\otimes M)\cong H_0(\GK,\St\otimes\F_2)\otimes_{\F_2}M$, with $T^K_{k,\ell}$ acting on the first factor.
\end{lemma}

\begin{proof}
Their elements are $\equiv I\pmod4$, hence $\equiv I\pmod 2$.
\end{proof}

\begin{lemma}[Borel--Serre duality]\label[lemma]{lem:duality}
There is an isomorphism $H^3(\GK,\F_2)\cong H_0(\GK,\St\otimes\F_2)$ under which the cohomological Hecke operators $T_{1,\ell}$, $T_{2,\ell}$ correspond either to $T^K_{1,\ell}$, $T^K_{2,\ell}$, or to $T^K_{2,\ell}$, $T^K_{1,\ell}$, the same alternative holding for all $\ell\nmid2q$.
\end{lemma}

\begin{proof}
Let $\overline{\Dsym}$ be the Borel--Serre bordification of $\Dsym$ \cite{BS}. It is a contractible manifold with corners with an action of $\GL_3(\Q)$; its boundary $\partial\overline{\Dsym}$ is homotopy equivalent to the Tits building $\mathcal T$, compatibly with the action of $\GL_3(\Q)$; and for every torsion-free arithmetic subgroup $\Gamma$ of $\SL_3(\Z)$ the quotient $Y_\Gamma=\Gamma\backslash\overline{\Dsym}$ is a compact manifold with corners of dimension $5$ whose interior is $\Gamma\backslash\Dsym$ \cite[\S\S7--8]{BS}.

\emph{Duality.} Since $\overline{\Dsym}$ is contractible, $H_k(\overline{\Dsym},\partial\overline{\Dsym};\F_2)\cong\tilde H_{k-1}(\partial\overline{\Dsym};\F_2)$, which is $\St\otimes\F_2$ for $k=2$ and zero otherwise, compatibly with $\GL_3(\Q)$. The relative chain complex $C_\bullet=C_\bullet(\overline{\Dsym},\partial\overline{\Dsym};\F_2)$ consists of free $\F_2[\Gamma]$-modules and $(C_\bullet)_\Gamma=C_\bullet(Y_\Gamma,\partial Y_\Gamma;\F_2)$, so the spectral sequence $H_p(\Gamma,H_q(C_\bullet))\Rightarrow H_{p+q}\bigl((C_\bullet)_\Gamma\bigr)$ \cite[Chapter~VII]{Brown} degenerates and gives an isomorphism
\[
\Phi_\Gamma\colon H_0(\Gamma,\St\otimes\F_2)\xrightarrow{\ \sim\ }H_2(Y_\Gamma,\partial Y_\Gamma;\F_2).
\]
Lefschetz duality with coefficients in $\F_2$ gives an isomorphism
\[
D_\Gamma\colon H^3(\Gamma,\F_2)=H^3(Y_\Gamma;\F_2)\xrightarrow{\ \sim\ }H_2(Y_\Gamma,\partial Y_\Gamma;\F_2),\qquad a\mapsto a\cap[Y_\Gamma].
\]
The isomorphism of the lemma is $\Phi_{\GK}^{-1}\circ D_{\GK}$.

\emph{Naturality.} Let $\Gamma'\subset\Gamma$ be of finite index and $\pi\colon Y_{\Gamma'}\to Y_\Gamma$ the covering. On relative chains the transfer $\pi^!$ sums the lifts of a chain, so under $\Phi$ it becomes $a\mapsto\sum_{\gamma\in\Gamma'\backslash\Gamma}\gamma a$ from $H_0(\Gamma,-)$ to $H_0(\Gamma',-)$, and $\pi_*$ becomes the natural projection. For $g\in\GL_3(\Q)$, the homeomorphism $Y_\Gamma\to Y_{g\Gamma g^{-1}}$, $x\mapsto gx$, becomes $a\mapsto ga$. Since $\pi^![Y_\Gamma]=[Y_{\Gamma'}]$, the projection formula gives $D_{\Gamma'}\circ\pi^*=\pi^!\circ D_\Gamma$ and $D_\Gamma\circ\operatorname{tr}_\pi=\pi_*\circ D_{\Gamma'}$, where $\operatorname{tr}_\pi$ is the cohomological transfer.

\emph{Hecke operators.} Let $g\in\Delta^{(k)}_K$ and $\Gamma_g=\GK\cap g^{-1}\GK g$, and let $p_1,p_2\colon Y_{\Gamma_g}\to Y_{\GK}$ be the maps induced by $x\mapsto x$ and $x\mapsto gx$. The Hecke operator of $\GK g\GK$ on $H^3(\GK,\F_2)$ is $\operatorname{tr}_{p_1}\circ p_2^*$ or $\operatorname{tr}_{p_2}\circ p_1^*$, according to the normalization. Factor $p_2$ as the homeomorphism $Y_{\Gamma_g}\to Y_{g\Gamma_gg^{-1}}$, $x\mapsto gx$, followed by the covering $Y_{g\Gamma_gg^{-1}}\to Y_{\GK}$. By the naturality statements, $D\circ\operatorname{tr}_{p_1}\circ p_2^*=p_{1*}\circ p_2^!\circ D$, and on Steinberg coinvariants $p_{1*}\circ p_2^!$ is
\[
a\longmapsto\sum_{\gamma\in g\Gamma_gg^{-1}\backslash\GK}g^{-1}\gamma\,a .
\]
The elements $g^{-1}\gamma$ represent the right cosets of $\GK$ in $\GK g^{-1}\GK$, since $\GK g^{-1}\gamma=\GK g^{-1}\gamma'$ if and only if $\gamma'\gamma^{-1}\in g\GK g^{-1}\cap\GK=g\Gamma_gg^{-1}$. Hence $\operatorname{tr}_{p_1}\circ p_2^*$ corresponds to the homological operator of $\GK g^{-1}\GK$, and in the same way $\operatorname{tr}_{p_2}\circ p_1^*$ corresponds to that of $\GK g\GK$. Finally, if $g\in\Delta^{(1)}_K$ then $\det g=\varepsilon\ell$ with $\varepsilon\ell\equiv1\pmod4$, and $\varepsilon\ell\,g^{-1}=\adj g$. The matrix $\adj g$ is congruent to $\adj I=I$ modulo $4$, lies in $P_q$ modulo $q$, and has elementary divisors $(\ell,\ell,1)$; so $\adj g\in\Delta^{(2)}_K$ and $\GK g^{-1}\GK=(\varepsilon\ell)^{-1}\Delta^{(2)}_K$. The scalar $\varepsilon\ell$ acts trivially on $\St\otimes\F_2$, so the homological operator of $\GK g^{-1}\GK$ is $T^K_{2,\ell}$. In the same way the inverse of $\Delta^{(2)}_K$ gives $T^K_{1,\ell}$. Since the normalization is the same for all $\ell$, this proves the lemma.
\end{proof}

Take $K$ as in \cref{lem:XK} and $S=\{2,q\}$, so that $K_p=\GL_3(\Z_p)$ for $p\notin S$. Let $\TT_S=\F_2[T_{1,\ell},T_{2,\ell},T_{3,\ell}^{\pm1}:\ell\notin S]$ be the spherical Hecke algebra away from $S$, acting on $H^i(X_K,\F_2)$ through the double cosets $Kt^{(k)}_\ell K$; it is commutative.

\begin{theorem}[Scholze {\cite[Theorem~1.0.3 and Corollary~5.4.3]{Scholze}}; see \cref{sec:intro}]\label{thm:scholze}
Let $\psi\colon\TT_S\to\Fb$ be a homomorphism such that $H^i(X_K,\F_2)\otimes\Fb$ contains a nonzero vector on which $\TT_S$ acts through $\psi$. Then there is a continuous semisimple representation $\rho_\psi\colon G_{\Q,S}\to\GL_3(\Fb)$, unique up to isomorphism, such that, for every prime $\ell\notin S$,
\[
\det\bigl(1-X\rho_\psi(\Frob_\ell)\bigr)=1+\psi(T_{1,\ell})X+\psi(T_{2,\ell})X^2+\psi(T_{3,\ell})X^3.
\]
\end{theorem}

In \cite[\S5.4]{Scholze}, let $e_k$ denote the $k$-th elementary symmetric polynomial in the normalized Satake parameters. For $\GL_3$, the coefficient of $X^k$ in Scholze's polynomial for geometric Frobenius is the eigenvalue of $(-1)^k\ell^{2k}e_k$. The cocharacter defining $t^{(k)}_\ell$ is minuscule, so the normalized Satake transform of the double-coset operator $T_{k,\ell}$ is $e_k$ times a power of $\ell$. Since $\ell$ is odd, the signs and powers of $\ell$ reduce to $1$ in $\F_2$, giving the coefficients $\psi(T_{k,\ell})$ in \cref{thm:scholze}.

\begin{theorem}\label{thm:attached}
Let $q\ge5$ be prime, $M$ a coefficient module, and $\psi$ an assignment $T(\ell,k)\mapsto\psi(T(\ell,k))\in\Fb$, for primes $\ell\nmid2q$ and $k=1,2$, such that $W(q,M)\otimes\Fb$ contains a nonzero vector $v$ with $T(\ell,k)v=\psi(T(\ell,k))v$ for all $\ell,k$. Then there is a continuous semisimple representation
\[
\rho\colon G_{\Q,\{2,q\}}\to\GL_3(\Fb)
\]
such that for every prime $\ell\nmid2q$ the characteristic polynomial of $\rho(\Frob_\ell)$ is
\[
f_\ell=x^3+\psi(T(\ell,1))x^2+\psi(T(\ell,2))x+1.
\]
\end{theorem}

\begin{proof}
Let $S=\{2,q\}$ and $K$ as above, and let $\TT_S$ act on $W(q,M)$ by $T_{k,\ell}\mapsto T(\ell,k)$, on $H_0(\GK,\St\otimes M)$ and $H_0(\GK,\St\otimes\F_2)$ by $T_{k,\ell}\mapsto T^K_{k,\ell}$, and on $H^3(X_K,\F_2)$ by Hecke operators. These are actions of $\TT_S$ because $T_{3,\ell}$ acts as the identity on all four spaces (\cref{lem:hecke}(d) and \cref{lem:Tthree}) and the operators in question commute: on $H^3(X_K,\F_2)$ because $\TT_S$ is commutative, on the homology groups of $\GK$ by \cref{lem:duality,lem:weight}, and on $W(q,M)$ by \cref{lem:compare}, since $\pi$ is surjective. Extend $\psi$ to $\TT_S$ by $\psi(T_{3,\ell}^{\pm1})=1$, which is consistent with \cref{lem:hecke}(d), and let $\mathfrak m=\ker\psi$, a maximal ideal of $\TT_S$.

Since $W(q,M)\otimes\Fb$ contains an eigenvector with eigensystem $\psi$, the localization $W(q,M)_{\mathfrak m}$ is nonzero. Localization is exact, so \cref{lem:compare} gives $H_0(\GK,\St\otimes M)_{\mathfrak m}\ne0$, and \cref{lem:weight} gives $H_0(\GK,\St\otimes\F_2)_{\mathfrak m}\ne0$. Let $s$ be the automorphism of $\TT_S$ exchanging $T_{1,\ell}$ and $T_{2,\ell}$ for all $\ell$. By \cref{lem:duality,lem:Tthree}, $H^3(X_K,\F_2)_{\mathfrak m'}\ne0$ for $\mathfrak m'=\mathfrak m$ or $\mathfrak m'=s(\mathfrak m)$. For a finite-dimensional module $N$ over the commutative ring $\TT_S$, $N_{\mathfrak m'}\ne0$ implies $N[\mathfrak m']\ne0$, and then $N[\mathfrak m']\otimes\Fb$ contains an eigenvector with eigensystem $\psi'=\psi$ or $\psi'=\psi\circ s$, respectively. \Cref{thm:scholze} gives $\rho_{\psi'}$. By the Frobenius formula in \cref{thm:scholze}, the characteristic polynomial of $\rho_{\psi'}(\Frob_\ell)$ is $f_\ell$ for every $\ell\notin S$ if $\psi'=\psi$, and $f_\ell^*$ for every $\ell\notin S$ if $\psi'=\psi\circ s$, since $s$ exchanges the coefficients of $x^2$ and $x$. In the first case put $\rho=\rho_{\psi'}$. In the second case every $\rho_{\psi'}(\Frob_\ell)$ has determinant $f_\ell^*(0)=1$, and let $\rho=\rho_{\psi'}^\vee$ be the contragredient, $\rho(g)={}^t\rho_{\psi'}(g)^{-1}$. It is continuous, semisimple and unramified outside $S$, with the same kernel as $\rho_{\psi'}$. If $A\in\GL_3(\Fb)$ has characteristic polynomial $f_\ell^*$, then $\det A=1$ and the eigenvalues of ${}^tA^{-1}$ are the inverses of those of $A$, so ${}^tA^{-1}$ has characteristic polynomial $x^3f_\ell^*(1/x)=f_\ell$. Hence $\rho(\Frob_\ell)$ has characteristic polynomial $f_\ell$ for every $\ell\notin S$.
\end{proof}

\section{The computation}\label{sec:computation}

By \cref{prop:presentation}, $W(q,M)$ is the cokernel of an explicit linear map over $\F_2$. The group of signed permutation matrices acts on $\PP$ through a quotient of order $24$; we choose a representative in each orbit, and every $\la x,n\ra$ is rewritten by \ref{r:mono} as $\la x_0,\sigma^{-1}n\ra$ with $x_0$ the representative of the orbit of $x$. The remaining relations are \ref{r:mono} for the stabilizers of the representatives and \ref{r:manin} for every $x\in\PP$ and every basis vector $n$ of $M$. At $q=157$ the set $\PP$ has $24\,807$ points in $1095$ orbits; for $M=V$ there are $3285$ generators, the relations have rank $3231$, and $\dim W(157,V)=54$.

The operators are computed by the formula of \cref{lem:hecke}(c), expanding $[HQ]$ by \cref{lem:AR}. The image of each basis vector is rewritten on the orbit representatives and reduced modulo the relations.

Let $E\subset W(q,M)\otimes\F_8$ be a common eigenspace of $T(3,1)$, $T(3,2)$, $T(5,1)$, $T(5,2)$. If $\dim E=1$, then $E$ is stable under every $T(\ell,k)$, since these commute with the four operators, so $E$ is spanned by a common eigenvector of all Hecke operators and defines an eigensystem $\psi$ with values in $\F_8$. We compute $\psi(T(\ell,k))$ for $\ell\le97$ by applying $T(\ell,k)$ to $E$. The Galois conjugates $\psi^2$, $\psi^4$ are then also eigensystems, since the operators are defined over $\F_2$.

\begin{theorem}\label{thm:157}
\begin{enumerate}[label=(\alph*)]
\item $\dim_{\F_2}W(157,V)=54$, and the characteristic polynomial of $T(3,1)$ on $W(157,V)$ is
\[
x^3\,(x+1)^9\,(x^5+x^3+1)^6\,(x^6+x^5+x^4+x^2+1)^2.
\]
\item The common eigenspace in $W(157,V)\otimes\F_8$ of $T(3,1),T(3,2),T(5,1),T(5,2)$ with eigenvalues $0,w,w,w^5$ is one-dimensional. On it $T(\ell,1)$ and $T(\ell,2)$ act by the scalars $(a_1(\ell),a_2(\ell))$ of \cref{tab:frob} for every prime $3\le\ell\le97$.
\end{enumerate}
\end{theorem}

The factor $x^3$ in (a) accounts for the eigensystem of (b) and its two Galois conjugates. The data at levels $223$ and $271$ are in \cref{tab:frob,tab:fingerprints}.

\begin{table}[ht]
\centering\footnotesize\setlength{\tabcolsep}{3.2pt}
\begin{tabular}{@{}r|lcr|lcr|lcr@{}}
\toprule
& \multicolumn{3}{c|}{$q=157$} & \multicolumn{3}{c|}{$q=223$} & \multicolumn{3}{c}{$q=271$}\\
$\ell$ & $(a_1,a_2)$ & type & $o$ & $(a_1,a_2)$ & type & $o$ & $(a_1,a_2)$ & type & $o$\\
\midrule
3 & $(0,w)$ & $3$ & 73 & $(w,w^4)$ & $1\,2$ & 63 & $(w,w^5)$ & $3$ & 73 \\
5 & $(w,w^5)$ & $3$ & 73 & $(0,w)$ & $3$ & 73 & $(0,w^4)$ & $3$ & 73 \\
7 & $(w^6,0)$ & $1\,2$ & 63 & $(w^5,w^3)$ & $1\,2$ & 63 & $(w^5,w^6)$ & $1\,2$ & 63 \\
11 & $(w^6,w)$ & $1^2\,1$ & 14 & $(0,1)$ & $1\,1\,1$ & 7 & $(w^5,w^4)$ & $3$ & 73 \\
13 & $(w^4,w^3)$ & $1^2\,1$ & 14 & $(w^4,w^6)$ & $3$ & 73 & $(w^6,w^6)$ & $1\,2$ & 9 \\
17 & $(1,w^6)$ & $1\,2$ & 21 & $(1,w^6)$ & $1\,2$ & 21 & $(w^5,w^5)$ & $1\,2$ & 9 \\
19 & $(w^4,1)$ & $3$ & 73 & $(w,1)$ & $3$ & 73 & $(1,w^4)$ & $3$ & 73 \\
23 & $(w^5,w)$ & $3$ & 73 & $(w^4,w^4)$ & $1\,1\,1$ & 7 & $(0,w^2)$ & $3$ & 73 \\
29 & $(w^2,w^3)$ & $3$ & 73 & $(w,0)$ & $3$ & 73 & $(w^5,w^5)$ & $1\,2$ & 9 \\
31 & $(w^2,w^3)$ & $3$ & 73 & $(w^4,w^5)$ & $3$ & 73 & $(w,w)$ & $1\,1\,1$ & 7 \\
37 & $(w^2,0)$ & $3$ & 73 & $(0,1)$ & $1\,1\,1$ & 7 & $(w^5,1)$ & $1\,2$ & 21 \\
41 & $(w^3,w^2)$ & $3$ & 73 & $(1,w^3)$ & $1\,2$ & 21 & $(w^3,0)$ & $1\,2$ & 63 \\
43 & $(w^4,w^3)$ & $1^2\,1$ & 14 & $(w^6,w^2)$ & $3$ & 73 & $(0,w^3)$ & $1\,2$ & 63 \\
47 & $(w^3,w^3)$ & $1\,2$ & 9 & $(w^3,w^5)$ & $1\,2$ & 63 & $(w^6,w^5)$ & $1\,2$ & 63 \\
53 & $(0,w^6)$ & $1\,2$ & 63 & $(1,0)$ & $1\,1\,1$ & 7 & $(0,w^3)$ & $1\,2$ & 63 \\
59 & $(w^6,w)$ & $1^2\,1$ & 14 & $(w,0)$ & $3$ & 73 & $(1,1)$ & $1^3$ & 4 \\
61 & $(0,w^3)$ & $1\,2$ & 63 & $(w^3,w^4)$ & $1^2\,1$ & 14 & $(1,w^6)$ & $1\,2$ & 21 \\
67 & $(w^2,w)$ & $1\,2$ & 63 & $(0,w^6)$ & $1\,2$ & 63 & $(w^3,w^3)$ & $1\,2$ & 9 \\
71 & $(w,w^6)$ & $1^2\,1$ & 14 & $(w^6,w^5)$ & $1\,2$ & 63 & $(w^5,w^6)$ & $1\,2$ & 63 \\
73 & $(w^5,1)$ & $1\,2$ & 21 & $(w^5,w^5)$ & $1\,2$ & 9 & $(w^4,w^5)$ & $3$ & 73 \\
79 & $(w^2,w^2)$ & $1\,1\,1$ & 7 & $(w^2,w^5)$ & $1^2\,1$ & 14 & $(w^4,w^4)$ & $1\,1\,1$ & 7 \\
83 & $(w,1)$ & $3$ & 73 & $(w,w^2)$ & $1\,2$ & 63 & $(w^4,w^3)$ & $1^2\,1$ & 14 \\
89 & $(w^2,0)$ & $3$ & 73 & $(w,w^3)$ & $3$ & 73 & $(w^5,w^6)$ & $1\,2$ & 63 \\
97 & $(1,1)$ & $1^3$ & 4 & $(w^6,w^2)$ & $3$ & 73 & $(0,w^4)$ & $3$ & 73 \\
\bottomrule
\end{tabular}
\caption{The eigensystems at levels $157$, $223$, $271$ in weight $V$: the eigenvalues $(a_1,a_2)=(\psi(T(\ell,1)),\psi(T(\ell,2)))$, the factorization type over $\F_8$ of $f_\ell=x^3+a_1x^2+a_2x+1$ ($3$ irreducible; $1\,2$ linear times irreducible quadratic; $1\,1\,1$ three distinct roots; $1^2\,1$ a double root; $1^3$ a triple root), and $o=\operatorname{ord}(x\bmod f_\ell)$, the order of $x$ in $\F_8[x]/(f_\ell)$. Every matrix with characteristic polynomial $f_\ell$ has order dividing $o$, with equality when $f_\ell$ is squarefree; for the types $1^2\,1$ and $1^3$ the order of $\rho(\Frob_\ell)$ is not determined by $f_\ell$ (for $f_\ell=(x+1)^3$ it may be $1$, $2$ or $4$). Here $\F_8=\F_2(w)$, $w^3=w+1$. Normalized at $T(3,1),T(3,2),T(5,1),T(5,2)$, the eigenvalues are $(0,w,w,w^5)$, $(w,w^4,0,w)$ and $(w,w^5,0,w^4)$.}\label{tab:frob}
\end{table}

\begin{proof}[Proof of \cref{thm:main}]
Let $q\in\{157,223,271\}$ and let $\psi_q$ be the eigensystem at level $q$ given by \cref{thm:157}(b) and its analogues, with values in $\F_8$ (\cref{tab:frob}). By \cref{thm:attached} there is a continuous semisimple representation $\rho_q\colon G_{\Q,\{2,q\}}\to\GL_3(\Fb)$ such that $\rho_q(\Frob_\ell)$ has characteristic polynomial
\[
f_\ell=x^3+\psi_q(T(\ell,1))x^2+\psi_q(T(\ell,2))x+1\in\F_8[x]
\]
for every prime $\ell\nmid2q$. We check the hypotheses of \cref{prop:image} with the primes $\ell_1$, $\ell_2$ of the table following \cref{thm:computation}.

\emph{Irreducible polynomials.} The polynomials
\begin{align*}
q=157,\ \ell_1=3:&\quad x^3+wx+1,\\
q=223,\ \ell_1=5:&\quad x^3+wx+1,\\
q=271,\ \ell_1=3:&\quad x^3+wx^2+w^5x+1
\end{align*}
take nonzero values at the eight elements of $\F_8$, as one checks directly. Being cubic, they are irreducible over $\F_8$.

\emph{Roots different from $1$.} By \cref{tab:frob}, the polynomials are $f_7=x^3+w^6x^2+1$ at $q=157$, $f_3=x^3+wx^2+w^4x+1$ at $q=223$ and $f_7=x^3+w^5x^2+w^6x+1$ at $q=271$. Using $w^3=w+1$, $w^4=w^2+w$, $w^5=w^2+w+1$, $w^6=w^2+1$ and $w^7=1$,
\begin{align*}
q=157:&\quad f_7(w)=w^3+w^8+1=(w+1)+w+1=0,\\
q=223:&\quad f_3(w^4)=w^{12}+w^9+w^8+1=w^5+w^2+w+1=0,\\
q=271:&\quad f_7(w^4)=w^{12}+w^{13}+w^{10}+1=w^5+w^6+w^3+1=0.
\end{align*}
In each case the root lies in $\F_8^\times\smallsetminus\{1\}$.

\Cref{prop:image} now shows that $\rho_q$ is conjugate to a surjection onto $\SL_3(\F_8)=L_3(8)$; the fixed field $K_q$ of its kernel is a Galois extension of $\Q$ with group $L_3(8)$, unramified at all primes $p\ne2,q$.

\emph{Distinctness.} The prime $37$ is unramified in all three fields. In the row $\ell=37$ of \cref{tab:frob} the three polynomials are squarefree, so $\rho_q(\Frob_{37})$ is semisimple and its order is the order of $x$ in $\F_8[x]/(f_{37})$, namely $73$, $7$ and $21$ for $q=157$, $223$ and $271$. Since $\rho_q$ induces an isomorphism $\Gal(K_q/\Q)\cong\SL_3(\F_8)$, the order of $\rho_q(\Frob_{37})$ is the residue degree of $37$ in $K_q$. The three residue degrees are different, so the three fields are pairwise distinct.

\emph{Linear disjointness.} Since $L_3(8)$ is nonabelian and simple and the three fields are pairwise distinct, \cref{lem:disjoint} shows that they are linearly disjoint and that
\[
\Gal(K_{157}K_{223}K_{271}/\Q)\cong L_3(8)^3.
\]
The compositum is unramified outside $\{2,157,223,271\}$, since each $K_q$ is. \end{proof}

\section{Verification}\label{sec:verification}

\Cref{thm:157} and its analogues at $223$ and $271$ are the output of programs, so we describe how they were checked.

The computation was carried out by two programs which share no code.
\begin{itemize}
\item The first computes $W(q,M)$ as a quotient of the space spanned by the symbols at orbit representatives, applies the formula of \cref{lem:hecke}(c) with the Hermite representatives $\cH^{(k)}_\ell$, and in \cref{lem:AR} takes $s$ to be a standard basis vector.
\item The second computes the dual space $W(q,V)^*$ as the space of functions on $\PP\times V$ satisfying \ref{r:mono} and \ref{r:manin}, finds the orbits by a breadth-first search over generators of the signed permutation group, enumerates the lattices $L$ directly ($L=\{v:v\cdot u\equiv0\pmod\ell\}$ for $k=1$ and $L=\ell\Z^3+\Z u$ for $k=2$, with $u\in\PP^2(\F_\ell)$), and in \cref{lem:AR} takes $s$ among ten short vectors, minimizing the support and size of $t$. It computes left eigenvectors, that is, eigenfunctionals.
\end{itemize}
At $q=157$, $223$ and $271$ the two programs give the same dimension ($54$, $83$, $97$), the same characteristic polynomials over $\F_2$ of $T(3,1)$, $T(3,2)$, $T(5,1)$, $T(5,2)$ and of $T(3,1)+T(5,2)$, $T(3,1)T(5,1)+T(3,2)$, $T(3,2)T(5,2)+T(3,1)^2+T(5,1)$ on the whole space, and the same eigensystems.

The Hecke operators were checked to map every relation \ref{r:mono}, \ref{r:manin} to a relation, for all $x\in\PP$ and all basis vectors $n$: in the first program for $q\in\{5,7,11\}$ in all four weights ($T(3,1)$, $T(3,2)$, and $T(5,1)$ at $q=7$) and at $q=157$ in weight $V$ for $T(3,1)$, $T(3,2)$ and $T(5,1)$; in the second program in weight $V$ for $T(\ell,1)$ and $T(\ell,2)$ at the pairs
\[
(q,\ell)\in\{(5,3),(5,7),(7,3),(7,5),(11,3),(11,5),(13,3),(13,5)\},
\]
always with $\ell\nmid2q$. In the second program the result was checked to be independent of the choice of bases of the lattices $L$, by random unimodular changes of basis. The operators commute in every case computed. Each eigenvalue in \cref{tab:frob} was computed from three different generators $\la x,n\ra$ on which the eigenfunctional is nonzero, with the same result, and for each of the three Galois-conjugate systems; the conjugate tables agree with the first after $w\mapsto w^2$, $w\mapsto w^4$.

For classical forms the predicted systems are known, which tests the definitions rather than only the code. Let $f$ be a newform of weight $2$, level $N$ and trivial nebentypus, with coefficients $a_\ell(f)$, and let $\bar\rho_f$ be its mod-$2$ representation with respect to a prime above $2$ of its coefficient field. For primes $\ell\nmid2N$, $\bar\rho_f(\Frob_\ell)$ has characteristic polynomial $x^2-a_\ell x+\ell\equiv x^2+a_\ell x+1$, so $\bar\rho_f\oplus1$ is a three-dimensional representation with Frobenius polynomials $(x^2+a_\ell x+1)(x+1)=x^3+(a_\ell+1)x^2+(a_\ell+1)x+1$, and one expects the eigensystem $T(\ell,1)=T(\ell,2)=a_\ell(f)+1$ modulo $2$ for $\ell\nmid2N$.
\begin{itemize}
\item At $N=11$, with $f$ the newform of the elliptic curve $11a$, both programs give $\dim W(11,V)=3$, and the characteristic polynomial of $T(\ell,1)$ and of $T(\ell,2)$ on $W(11,V)$ is $(x+a_\ell+1)^2(x+1)$ for all $13$ primes $3\le\ell\le47$, $\ell\ne11$.
\item At $N=97$ the newform $f$ with label 97.2.a.a in the LMFDB has coefficients in the cubic field $\Q(\zeta_7)^+$ of discriminant $49$, in which $2$ is inert, so that $a_\ell(f)\bmod2$ lies in $\F_8$. On $W(97,\F_2)$, of dimension $18$, the irreducible cubic factor of the characteristic polynomial of $T(\ell,1)$ equals the minimal polynomial of $a_\ell(f)+1$ modulo $2$ for all primes $3\le\ell\le23$ other than $19$; for $\ell=19$, $a_{19}(f)+1\equiv0$ modulo the prime above $2$ and there is no irreducible cubic factor. In all these cases $T(\ell,2)$ has the same characteristic polynomial as $T(\ell,1)$.
\end{itemize}
These comparisons are prime by prime: the observed characteristic polynomials agree at the tested primes with those predicted by the newforms. They check the definitions and the programs; they do not identify an eigensystem of $W(N,M)$ with that of a newform at all primes.

The search of \cref{sec:search} computes, in three separate runs of the first program, the eigenvalues of $T(\ell,1)$ and $T(\ell,2)$ for $\ell\in\{3,5,7,11\}$ in the weights $V$, $V^*$ and $\sltr$. At each of the levels $157$, $223$, $271$, the eigenvalues at these primes of the system of \cref{tab:frob} also occur on a one-dimensional eigenspace in weight $\sltr$, and, up to Galois conjugacy and with $a_1$ and $a_2$ exchanged, on a one-dimensional eigenspace in weight $V^*$ and on another one in weight $\sltr$. We have compared only these eight eigenvalues, not the full Hecke characters, so we do not claim that the systems in different weights coincide. Each of these eigenlines is, however, a source of $L_3(8)$-extensions in its own right. For instance, the eigenline in $W(157,\sltr)\otimes\F_8$ has the eigenvalues $(0,w)$ at $\ell=3$ and $(w^6,0)$ at $\ell=7$, and since it is one-dimensional, all its eigenvalues lie in $\F_8$. By \cref{thm:attached} with $M=\sltr$ and the argument in the proof of \cref{thm:main}, it gives a Galois extension of $\Q$ with group $L_3(8)$, unramified outside $\{2,157\}$. Whether this is the field $K_{157}$ is open.

By Chebotarev's theorem the limiting proportion of primes whose Frobenius polynomial has a given factorization type is the proportion of elements of $\SL_3(\F_8)$ whose characteristic polynomial has that type. \Cref{tab:cheb} compares the $72$ polynomials of \cref{tab:frob} with these limiting Chebotarev proportions; with so few primes this is only a plausibility check.

\begin{table}[ht]
\centering\small
\begin{tabular}{@{}lccc@{}}
\toprule
type & in $\SL_3(\F_8)$ & observed & count\\
\midrule
irreducible & $72/219\approx0.329$ & $0.36$ & $26$\\
linear $\times$ irreducible quadratic & $56/126\approx0.444$ & $0.40$ & $29$\\
three distinct roots & $30/294\approx0.102$ & $0.10$ & $7$\\
repeated root, not $(x+1)^3$ & $\approx0.109$ & $0.11$ & $8$\\
$(x+1)^3$ & $8^6/|\SL_3(\F_8)|\approx0.016$ & $0.03$ & $2$\\
\bottomrule
\end{tabular}
\caption{Factorization types of the $72$ Frobenius polynomials in \cref{tab:frob}, compared with the limiting Chebotarev proportions, that is, the proportions of elements of $\SL_3(\F_8)$ with characteristic polynomial of that type.}\label{tab:cheb}
\end{table}

\section{The search}\label{sec:search}

The levels $157$, $223$, $271$ were found by the following search. For every prime $5\le q\le300$ and $M\in\{\F_2,V,V^*,\sltr\}$ we computed $W(q,M)$ and the operators $T(\ell,1)$, $T(\ell,2)$ for $\ell\in\{3,5,7,11\}$, $\ell\ne q$, and all their common eigensystems over $\F_8$ with at least one eigenvalue outside $\F_2$. We say a system is \emph{self-reciprocal on the test set} if $T(\ell,1)$ and $T(\ell,2)$ have the same eigenvalue $a$ for each of these $\ell$; then $f_\ell=f_\ell^*=(x+1)(x^2+(a+1)x+1)$ at each tested prime, as for a representation of the form $\sigma\oplus1$. This finite test is only used to select candidates: a representation with image $\SL_3(\F_8)$ can have such factorizations at every prime in a finite test set (for instance at primes that split completely in its fixed field).

\begin{itemize}
\item In weight $\F_2$, such eigensystems occur at the $26$ levels
\begin{gather*}
59, 71, 83, 97, 101, 107, 109, 113, 127, 139, 149, 151, 173,\\
179, 191, 199, 211, 223, 227, 233, 239, 251, 277, 281, 283, 293,
\end{gather*}
all self-reciprocal on the test set. At $q=97$ the observed characteristic polynomials agree at the tested primes with those predicted by the newform 97.2.a.a of \cref{sec:verification}.
\item In weight $V$, such eigensystems occur at the $30$ levels
\begin{gather*}
59, 67, 71, 83, 97, 101, 107, 109, 113, 127, 139, 149, 151, 157, 173,\\
179, 181, 191, 199, 211, 223, 227, 233, 239, 251, 271, 277, 281, 283, 293.
\end{gather*}
They are self-reciprocal on the test set except at $q=157$, $223$ and $271$, where in each case there is exactly one system, up to Galois conjugacy, that is not, with a one-dimensional eigenspace. Weights $V^*$ and $\sltr$ give the same $30$ levels. In weight $V^*$ the systems that are not self-reciprocal on the test set again occur only at $157$, $223$, $271$, one at each level up to Galois conjugacy, with the eigenvalues at the tested primes of the system in weight $V$ with $a_1$ and $a_2$ exchanged; in weight $\sltr$ the systems found in weights $V$ and $V^*$ both occur at these three levels, as far as the eigenvalues at the tested primes show (\cref{sec:verification}).
\end{itemize}
In particular, among the levels and weights searched, systems that are not self-reciprocal on the test set occur only at the three levels $157$, $223$ and $271$; in weight $V$ there is exactly one at each of these levels up to Galois conjugacy, and these are the systems of \cref{tab:frob} used in \cref{thm:main}.

\begin{table}[ht]
\centering\small
\begin{tabular}{@{}rrrr@{}}
\toprule
$q$ & points of $\PP$ & orbits & $\dim W(q,V)$\\
\midrule
157 & 24\,807 & 1\,095 & 54\\
223 & 49\,953 & 2\,167 & 83\\
271 & 73\,713 & 3\,175 & 97\\
\bottomrule
\end{tabular}
\qquad
\begin{tabular}{@{}rl@{}}
\toprule
$q$ & characteristic polynomial of $T(3,1)$ on $W(q,V)$\\
\midrule
157 & $x^3(x+1)^9(x^5+x^3+1)^6(x^6+x^5+x^4+x^2+1)^2$\\
223 & $x^{25}(x+1)^{31}(x^3+x+1)(x^4+x+1)^6$\\
271 & $x^{29}(x+1)^{29}(x^3+x+1)(x^6+x^5+x^4+x+1)^6$\\
\bottomrule
\end{tabular}
\caption{Sizes of the computations and characteristic polynomials of $T(3,1)$, for reproducibility.}\label{tab:fingerprints}
\end{table}

\section{Remarks and further directions}\label{sec:remarks}

We show that in the adjoint weight at level $\Gamma_0(157)$ the Steinberg homology has no characteristic-zero part, so that the mod-$2$ classes there come entirely from torsion.

Let $W_\Z(q,L)=H_0(\Gz,\St\otimes L)$ for $L=\sltr(\Z)$, on which matrices act by $g\cdot X=gX\adj(g)$, the adjoint representation twisted by the determinant. Then $W_\Z(q,L)\otimes\F_2=W(q,\sltr)$ by right exactness, and $W_\Z(q,L)\otimes\Q\cong H^3(\Gz,\sltr(\Q))$. We computed $W_\Z(157,L)\otimes\F_p$ for $p=1073741789$, using the presentation of \cref{prop:presentation} with the signs of \cref{thm:bykovskii} and the relation $[U\sigma]=\operatorname{sgn}(\pi_\sigma)[U]$ for signed permutation matrices $\sigma$ of determinant one with permutation part $\pi_\sigma$, and found that it is zero. Since $W_\Z(157,L)$ is a finitely generated abelian group whose reduction modulo $p$ vanishes, it is finite, of order prime to $p$; in particular $H^3(\Gamma_0(157),\sltr(\Q))=0$. On the other hand $W(157,\sltr)=W_\Z(157,L)\otimes\F_2$ has dimension $88$, so it comes entirely from the $2$-primary torsion of $W_\Z(157,L)$. This applies to the eigenline of $W(157,\sltr)$ described in \cref{sec:verification}. The computation says nothing about the standard weight $V$, about the levels $223$ and $271$, or about the level $K$ of \cref{sec:bridge}.

As a check of the integral program we ran it in trivial weight at $q=11,53,61$. The dimension of $W_\Z(q,\Z)\otimes\F_p$ is an upper bound for $\dim H^3(\Gamma_0(q),\Q)$; for each prime $p$ used it is $2$, $10$, $10$, respectively, and these are the dimensions of $H^3(\Gamma_0(q),\mathbb{C})$ tabulated by van Geemen, van der Kallen, Top and Verberkmoes \cite{vGKTV}. (Their $\Gamma_0(N)$ is the image of ours under the automorphism $g\mapsto w\,{}^tg^{-1}w^{-1}$ of $\SL_3(\Z)$, where $w$ is the permutation matrix exchanging $e_1$ and $e_3$.) At $q=11$, for $\ell=3,5,7$ and each prime $p$ used, the eigenvalues of $T(\ell,1)$ modulo $p$ are the reductions of $\ell^2+a_\ell$ and $1+\ell a_\ell$, with $a_\ell$ the coefficients of the elliptic curve $11a$. At $q=53$, for each of the four primes $p$ used, the characteristic polynomial of $T(3,1)$ modulo $p$ is the reduction of
\[
(x+8)(x-6)(x^3-12x^2+12x+26)(x^3-30x^2+296x-962)(x^2+2x+12).
\]
The first four factors are the characteristic polynomials of $1+3a_3(f)$ and $9+a_3(f)$ for the two Galois orbits of weight-two newforms $f$ of level $53$; they account for $8=2\dim S_2(\Gamma_0(53))$ of the $10$ dimensions. The remaining two dimensions are the cuspidal part, by the relation $\dim H^3=\dim H^3_{\mathrm{cusp}}+2\dim S_2(\Gamma_0(p))$ at prime level, as stated in \cite{vGKTV}, and on them $T(3,1)$ has the non-real eigenvalues $-1\pm\sqrt{-11}$.

The action of $L_3(8)$ on the $73$ points of $\PP^2(\F_8)$ is faithful and transitive, so the fixed field of a point stabilizer in $K_{157}$ has degree $73$ and Galois closure $K_{157}$. Finding a defining polynomial for this field remains open; once found, its Galois group could be certified by standard methods, independently of Scholze's theorem. Since $157\nmid|L_3(8)|$, any ramification at $157$ is tame. We have not determined the inertia group at $2$.

We have not determined whether $\rho_{157}$ is ramified at $157$. \Cref{thm:main} bounds the set of ramified primes, but it gives no information on conductor exponents, at $2$ or at $157$. If the exponent of $157$ in the prime-to-$2$ Artin conductor of $\rho_{157}$ is one, then the image of inertia at $157$, which is tame and hence cyclic, fixes a plane and has determinant one, so it is generated by a transvection.

The method applies wherever a group of Lie type is the image of a three-dimensional mod-$p$ representation. The group $U_3(8)$ is the quotient of $\SU_3(8)\subset\GL_3(\F_{64})$ by its center of order $3$. Starting from a mod-$2$ eigensystem in $W(q,M)$ with values in $\F_{64}$, one would have to show that the attached $\rho$ preserves a nondegenerate Hermitian form relative to $\F_{64}/\F_8$ and has determinant one, so that it can be conjugated into $\SU_3(8)$; exclude the proper subgroups of $\SU_3(8)$ by Frobenius data; and pass to the projective image. The symmetry $f_\ell^*=\bar f_\ell$ for all $\ell\notin S$, where the bar is the automorphism of $\F_{64}$ over $\F_8$, would give such a form by the Brauer--Nesbitt theorem, but a computation verifies it only at finitely many primes.

\section*{Computations}
The programs are written in Python, using NumPy, SymPy and python-flint. They are archived with all logs, together with this paper, at \url{https://doi.org/10.5281/zenodo.24498549}; a \path{README.md} file describes how to reproduce each statement. The files are
{\raggedright
\begin{itemize}
\item \path{gl3mod2.py}, \path{gl3w.py}: first implementation (spaces $W(q,M)$ for $M\in\{\F_2,V,V^*,\sltr\}$, Hecke operators, self-tests); \path{scan8.py}, \path{scanw.py}: the search of \cref{sec:search}; \path{cand157.py}: eigensystems at a given level;
\item \path{impl2.py}, \path{run2.py}: second implementation and comparison; the command \texttt{python3 run2.py $q$ 100 compare}, for $q=157,223,271$, produces the normalized eigenlines of \cref{tab:frob} and the data of \cref{tab:fingerprints};
\item \path{impl3.py}, \path{run3.py}: the integral version with signs, used in characteristic zero (\cref{sec:remarks}), with logs \path{run3_*.log} and characteristic polynomials \path{cp_*.json};
\item \path{val11.py}, \path{val97.py}: comparison with classical modular forms (the second uses PARI/GP);
\item logs \path{scanw_*.log}, \path{run2_157.log}, \path{run2_223.log}, \path{run2_271.log}.
\end{itemize}\par}
At level $157$ the computation of $W(157,V)$ and of the Hecke operators for $\ell\le97$ takes about ten minutes on a laptop.

The supplementary archive \path{L38-Theorem-B-verification-2026-11-24.zip} contains a standalone implementation written by OpenAI Codex from the modular-symbol presentation. It reproduces \cref{thm:computation} at all three levels. The archive includes the source, the run transcript, and a comparison with \cref{tab:frob,tab:fingerprints} of this paper. It is part of the Zenodo record cited above.

{\raggedright

\par}

\end{document}